\documentclass[reqno]{amsart}
\usepackage[OT1]{fontenc}
\usepackage{amsmath,amssymb,amsthm}
\usepackage[colorlinks=true]{hyperref}
\hypersetup{
  pdftitle={On Gamow's liquid drop model in dimension two},
  pdfauthor={Senping Luo and Juncheng Wei}
}

\let\oldbibliography\thebibliography
\renewcommand{\thebibliography}[1]{%
  \oldbibliography{#1}%
  \setlength{\itemsep}{0pt}%
}

\numberwithin{equation}{section}
\newtheorem{theorem}{Theorem}[section]
\newtheorem{proposition}{Proposition}[section]
\newtheorem{lemma}{Lemma}[section]
\newtheorem{corollary}{Corollary}[section]

\newcommand{\EE}{\mathcal E}
\newcommand{\dd}{\,d}
\newcommand{\diam}{\operatorname{diam}}

\begin{document}

\title[On Gamow's liquid drop model in dimension two]{\bfseries On Gamow's liquid drop model in dimension two}

\author{Senping Luo}
\address[S.~Luo]{School of Mathematics and statistics, Jiangxi Normal University, Nanchang, 330022, China}
\email[S.~Luo]{luosp1989@163.com}

\author{Juncheng Wei}
\address[J.~Wei]{Department of Mathematics, Chinese University of Hong Kong, Shatin, NT, Hong
Kong}
\email[J.~Wei]{wei@math.cuhk.edu.hk}
\date{}

\begin{abstract}
We classify the minimizers of $P(E)+D(E)$ for $E\subset\mathbb R^2$ of area $V>0$, where $P(E)$ is the perimeter and $D(E)=\tfrac12\iint_{E\times E}|x-y|^{-1}\,dx\,dy$. For $V_*:=3\pi/(2\sqrt2)$, the disk is the unique minimizer up to translation when $V\le V_*$. For $V>V_*$ the infimum is unattained. We further characterize all the generalized minimizers (consists of $n$ disks of area $V/n$) in the sense of Kn\"upfer, Muratov and Novaga \cite[Definition~4.3]{kmn}. The optimal count changes from $n$ to $n+1$ at $V_n=(3\pi/4)\sqrt{n(n+1)}$, with both counts optimal at $V_n$. We also prove $P(E)D(E)\ge(16/3)|E|^2$. For a planar convex body $K$ of positive area, we define
\[
 I_2(K)=\int_0^\pi\int_{\mathbb R}\ell_K(\theta,s)^2\,ds\,d\theta,
\]
where $\ell_K(\theta,s)$ is the chord length in direction $\theta$ at signed normal offset $s$. Since $I_2(K)=2D(K)$, we prove Heinrich's 2009 conjecture \cite{heinrich} that $P(K)I_2(K)\ge(32/3)|K|^2$, with equality precisely for disks. This is the planar second-moment case of a broader question posed by P.~J.~Davy in 1984 \cite{davy} on sharp lower bounds for ratios of secant-length moments.
\end{abstract}
\maketitle

\section{Introduction and main results}\label{sec:intro}
For a measurable set $E\subset\mathbb R^2$ with $0<|E|<\infty$ and $P(E)<\infty$, we define
\begin{equation}\label{energy}
 D(E)=\frac12\iint_{E\times E}\frac{\dd x\dd y}{|x-y|},\qquad
 \EE(E)=P(E)+D(E),\qquad e(V)=\inf_{|E|=V}\EE(E).
\end{equation}
This is the classical Gamow's liquid drop model in dimension two (Gamow \cite{Gamow}, Choksi, Muratov and Topaloglu \cite{cmt}).
We identify sets up to null sets. We take the charge density to be uniform on $E$ and restrict the three-dimensional Coulomb kernel to the plane. Choksi, Muratov and Topaloglu \cite[p.~1281]{cmt} discuss this planar interaction in models of charge condensation in high-temperature superconductors. For the conducting model with variable charge distribution, see Muratov, Novaga and Ruffini \cite{mnr}.

We write $B[V]$ for a disk of area $V$ and $B_R$ for a disk of radius $R$. Since $P(B_R)=2\pi R$ and $D(B_R)=8\pi R^3/3$,
\begin{equation}\label{f}
 f(V):=\EE(B[V])=2\sqrt{\pi V}+\frac{8V^{3/2}}{3\sqrt\pi},
 \qquad V_*:=\frac{3\pi}{2\sqrt2},\qquad f(V_*)=2f(V_*/2).
\end{equation}
By separating two disks of area $V/2$, we obtain
\[
 e(V)\le 2f(V/2)\quad(V>0),\qquad 2f(V/2)<f(V)\iff V>V_*.
\]
Frank \cite[Section~2]{frank-survey} discusses whether this crossing separates ball minimality from nonattainment in the general Riesz model. We prove that it does for the planar kernel $|x-y|^{-1}$.

Kn\"upfer and Muratov \cite{km} proved uniqueness of the disk for small areas and nonattainment for large areas. For $|x-y|^{-\alpha}$ they identified the sharp threshold for sufficiently small $\alpha>0$. Muratov and Zaleski \cite{mz} gave the explicit range $0<\alpha\le0.034$. For small areas, the ball-minimality theorem of Figalli, Fusco, Maggi, Millot and Morini \cite[Theorem~1.3]{ffmmm} also applies to \eqref{energy}. Frank and Nam \cite[Theorem~1]{fn} proved existence up to and including the equal-ball threshold for $d\ge2$, $0<\alpha<d$. We use their result at $(d,\alpha,V)=(2,1,V_*)$. For the classification in the three-dimensional Coulomb model, see Chodosh and Gianocca \cite{cg}.

Following Kn\"upfer, Muratov and Novaga \cite[Definition~4.3]{kmn}, we call $(E_1,\ldots,E_N)$, $0<|E_j|<\infty$, a \emph{generalized minimizer} at area $V$ if
\[
 \sum_{i=1}^N |E_i|=V,\qquad \sum_{i=1}^N\EE(E_i)=e(V).
\]
We identify families up to independent translations and permutations. Existence follows from Novaga and Pratelli \cite[Proposition~1.2]{np}.

\begin{theorem}\label{main}
Let $V_0=0$ and $V_n=(3\pi/4)\sqrt{n(n+1)}$ for $n\ge1$, so that $V_1=V_*$. For the energy \eqref{energy}, the following assertions hold.
\begin{enumerate}
\item For $0<V\le V_*$ the disk $B[V]$ is the unique minimizer up to translation. For $V>V_*$ the infimum is not attained.
\item At every area,
\begin{equation}\label{optimal-energy}
 e(V)=\min_{n\ge1}n f(V/n)
 =\min_{n\ge1}\left(2\sqrt{\pi n V}+\frac{8V^{3/2}}{3\sqrt{\pi n}}\right).
\end{equation}
\item For $V_{n-1}<V<V_n$, the generalized minimizer consists of $n$ disks of area $V/n$. At $V=V_n$ there are exactly two generalized minimizers. One consists of $n$ disks of area $V_n/n$, the other of $n+1$ disks of area $V_n/(n+1)$.
\end{enumerate}
\end{theorem}

Theorem~\ref{main} answers the planar second-moment case of a broader question posed by P.~J.~Davy in 1984 \cite[p.~246]{davy}. For a planar convex body $K$ of positive area, let $\mu_j(K)$ denote the $j$th chord-length moment under invariant line measure normalized on lines meeting $K$. Since $\mu_1(K)=\pi|K|/P(K)$ and $\mu_2(K)=I_2(K)/P(K)$, Heinrich's conjecture \cite{heinrich} reads
\[
 \frac{\mu_2(K)}{\mu_1(K)^2}
 =\frac{P(K)I_2(K)}{\pi^2|K|^2}\ge\frac{32}{3\pi^2},
\]
with equality precisely for disks. We derive this case of Heinrich's moment-ratio conjecture \cite[Conjecture~1, $d=2$, $k=1$]{heinrich14} in Corollary~\ref{chord}.

For $|E|=V$, we set
\begin{equation}\label{scaled}
 p=\frac{P(E)}{P(B[V])},\qquad q=\frac{D(E)}{D(B[V])},\qquad
 V_c=\frac{3\pi}{4},\qquad t=\frac{V}{V_c}.
\end{equation}
The isoperimetric and Riesz rearrangement inequalities give $p\ge1$ and $0<q\le1$. In these variables,
\[
 \frac{\EE(E)}{2\sqrt{\pi V}}=p+tq,\qquad
 \frac{n f(V/n)}{2\sqrt{\pi V}}=\sqrt n+\frac{t}{\sqrt n}.
\]
The energies for $n=1,2$ agree at $t=\sqrt2$. We show that every minimizer at this area has $p=1$.

In Section~\ref{sec:rigidity}, we prove rigidity at $V_*$ using $9q\ge16p-7p^3$ for simply connected drops and the first three chord moments for the remaining perimeter range. In Section~\ref{sec:global}, we prove Theorem~\ref{main} for all $V>0$ and deduce Heinrich's conjecture from $e(V_n)$.

\section{Disk rigidity at the first transition}\label{sec:rigidity}
We prove that every minimizer at $V_*$ satisfies $p=1$. For $1<p<1063/1000$ the boundary equation excludes holes, allowing a conformal estimate. For $p\ge1063/1000$ we use chord lengths of connected drops.

\subsection{A conformal lower bound for the Coulomb energy}\label{sec:conformal-rigidity}

\begin{proposition}\label{prop:conformal}
Let $E$ be a bounded simply connected Jordan domain with $C^1$ boundary. In the notation of \eqref{scaled}, we have
\begin{equation}\label{eq:conformal-line}
 q\geq\frac{16p-7p^3}{9}.
\end{equation}
\end{proposition}

Let $dA$ be planar area measure and $\mathbb D=\{z:|z|<1\}$. After scaling to $P(E)=2\pi$, we choose a Riemann map $f:\mathbb D\to E$ and a holomorphic $g$ with $g^2=f'$. With $\langle z^j,z^k\rangle_{H^2}=\delta_{jk}$, the boundary length formula for rectifiable Jordan domains \cite{duren} and the substitution $x=f(z)$ give
\begin{equation}\label{eq:conformal-normalize}
 \|g\|_{H^2}^2=1,\qquad b:=\frac{|E|}{\pi}
 =\frac1\pi\int_{\mathbb D}|g|^4\,dA=p^{-2}.
\end{equation}
Since $D(\sqrt b\,\mathbb D)=b^{3/2}D(\mathbb D)$, it suffices to prove
\begin{equation}\label{eq:conformal-unscaled}
 \frac{D(E)}{D(\mathbb D)}\geq\frac{16b-7}{9},\qquad D(\mathbb D)=\frac{8\pi}{3}.
\end{equation}
We write $D(E)$ as a squared bidisk norm and compare the first three even terms of the diagonal expansion of Hedenmalm, Shimorin and Sola \cite{hss} with squared norms of projections onto symmetric Hardy tensor subspaces generated in degrees $0,2,4$.

\subsubsection*{The first three diagonal restrictions}
For $s\in\{-1,3,7\}$, let $\mathcal H_s$ consist of holomorphic functions on $\mathbb D^2$ with finite norm
\[
 \|F\|_s^2=\frac12\int_{\mathbb D}\int_{\mathbb D}
 |F(z,w)|^2|z-w|^s\,dA(z)dA(w),\qquad C_s=\|1\|_s^2.
\]
For $\nu=(s+4)/2$ and $h(z)=F(z,z)$, let $T_\nu h$ be the orthogonal projection of $F$ onto the closed span of the kernels at $(a,a)$, $a\in\mathbb D$. Then
\begin{equation}\label{eq:diagonal-lift}
 (T_\nu h)(z,w)=\frac1{\mathrm B(\nu,\nu)}\int_0^1
 h(tz+(1-t)w)t^{\nu-1}(1-t)^{\nu-1}\,dt,
\end{equation}
and
\begin{equation}\label{eq:diagonal-trace-norm}
 \|T_\nu h\|_s^2=C_s\,\frac{2\nu-1}{\pi}\int_{\mathbb D}(1-|z|^2)^{2\nu-2}|h(z)|^2\,dA(z).
\end{equation}
Averaging over simultaneous rotations gives $F(0,0)=C_s^{-1}\langle F,1\rangle_s$. Each disk automorphism $\phi$ acts unitarily by
\[
 F\longmapsto (\phi'(z)\phi'(w))^{\nu/2} F(\phi(z),\phi(w))
\]
with consistent holomorphic powers, since
$|\phi(z)-\phi(w)|^2=|\phi'(z)\phi'(w)|\,|z-w|^2$. The kernel at $(a,a)$ therefore equals
\[
 C_s^{-1}(1-z\bar a)^{-\nu}(1-w\bar a)^{-\nu}.
\]
At $w=z$ this is the weighted Bergman kernel for \eqref{eq:diagonal-trace-norm}. The beta integral in \eqref{eq:diagonal-lift} sends $(1-z\bar a)^{-2\nu}$ to $(1-z\bar a)^{-\nu}(1-w\bar a)^{-\nu}$. Both identities follow by density of the kernels.

The divided difference of the univalent map $f$ is holomorphic and nonvanishing throughout $\mathbb D^2$. We take its square root equal to $g$ on the diagonal and set
\[
 G(z,w)=g(z)^2g(w)^2\left(\frac{z-w}{f(z)-f(w)}\right)^{1/2}.
\]
Symmetry and $\dd A(f(z))=|f'(z)|^2\dd A(z)$ give
\[
 G(w,z)=G(z,w),\qquad G(z,z)=g(z)^3,\qquad \|G\|_{-1}^2=D(E).
\]
We subtract successive diagonal projections by setting
\begin{align*}
 h_0(z)&=G(z,z), &F_2(z,w)&=\frac{G(z,w)-(T_{3/2}h_0)(z,w)}{(z-w)^2},\\
 h_2(z)&=F_2(z,z), &F_4(z,w)&=\frac{F_2(z,w)-(T_{7/2}h_2)(z,w)}{(z-w)^2},\\
 h_4(z)&=F_4(z,z).
\end{align*}
Both numerators vanish on $z=w$ and are even in $z-w$ at fixed $z+w$. They are therefore divisible by $(z-w)^2$, so $F_2,F_4$ are holomorphic. Orthogonality, $\|(z-w)^2 F\|_s=\|F\|_{s+4}$ and \eqref{eq:diagonal-trace-norm} give
\begin{equation}\label{eq:three-diagonal-terms}
 \frac{D(E)}{C_{-1}}\geq
 \frac2\pi\int_{\mathbb D}(1-|z|^2)|h_0|^2\,dA
 +\frac{C_3}{C_{-1}}\frac6\pi\int_{\mathbb D}(1-|z|^2)^5 |h_2|^2\,dA
 +\frac{C_7}{C_{-1}}\frac{10}\pi\int_{\mathbb D}(1-|z|^2)^9 |h_4|^2\,dA.
\end{equation}
For $\omega(r)=|\mathbb D\cap(\mathbb D+r)|$ we have $\omega(2)=0$ and $\omega'(r)=-\sqrt{4-r^2}$ on $(0,2)$. In polar coordinates $C_s=\pi\int_0^2r^{s+1}\omega(r)\,dr$, so integration by parts gives
\[
 C_s=\frac{\pi}{s+2}\int_0^2 r^{s+2}\sqrt{4-r^2}\,dr,
 \quad C_{-1}=\frac{8\pi}{3},\quad C_3=\frac{1024\pi}{525},
 \quad \frac{C_7}{C_{-1}}=\frac{32768}{10395}.
\]

Write $g_j=g^{(j)}/j!$. For the Schwarzian derivative $S_f=f'''/f'-\tfrac32(f''/f')^2$, we have
\begin{align}
 h_0&=g^3,\qquad h_2=\frac{35}{192}g^3 S_f,\label{eq:two-transverse-jets}\\
 h_4&=\frac{33}{1280}\left(3g_0^2g_4-12g_0g_1g_3+9g_0g_2^2\right)
       +\frac{11}{2048}g^3 S_f^2.\label{eq:four-transverse-jet}
\end{align}
Expand $G(x+y,x-y)=a_0(x)+a_2(x)y^2+a_4(x)y^4+O(y^6)$ for $x\in\mathbb D$. In \eqref{eq:diagonal-lift} the second and fourth moments of $2t-1$ are $1/(2\nu+1)$ and $3/((2\nu+1)(2\nu+3))$. Comparing coefficients in the two projections gives
\begin{equation}\label{eq:diagonal-jet-recipe}
 h_2=\frac14\left(a_2-\frac{h_0''}{8}\right),\qquad
 h_4=\frac1{16}\left(a_4-\frac{a_2''}{16}+\frac{h_0^{(4)}}{384}\right).
\end{equation}
The coefficients $a_2,a_4$ follow by expanding
\[
 G(x+y,x-y)=
 \frac{g(x+y)^2g(x-y)^2}{\bigl(\frac12\int_{-1}^1 g(x+ty)^2\,dt\bigr)^{1/2}}.
\]
Here the square root equals $g(x)$ at $y=0$. Substitution in \eqref{eq:diagonal-jet-recipe} with $S_f=2g''/g-4(g'/g)^2$ gives \eqref{eq:two-transverse-jets} and \eqref{eq:four-transverse-jet}.

\subsubsection*{The Hardy-space comparison}
We use the Hardy inner product for which the tensor monomials are orthonormal. Then $\Psi=g^{\otimes3}\in\operatorname{Sym}^3H^2$ has norm one by \eqref{eq:conformal-normalize}. On polynomials set
\[
 L=\sum_{i=1}^3\partial_{z_i},\qquad L^*=\sum_{i=1}^3(z_i^2\partial_{z_i}+z_i),\qquad
 N=\sum_{i=1}^3 z_i\partial_{z_i}.
\]
Call a degree-$m$ homogeneous polynomial $U$ primitive if $LU=0$. Then $[L,L^*]=2N+3$ gives
\[
 \|(L^*)^jU\|^2=j!(2m+3)_j\|U\|^2,\qquad (a)_j=a(a+1)\cdots(a+j-1).
\]
Indeed, commuting $L$ past each factor gives $L(L^*)^jU=j(2m+j+2)(L^*)^{j-1}U$ for $j\ge1$, and iteration gives the stated norm. By adjointness, orthogonal primitives, including those of different degrees, generate orthogonal subspaces. Iterating the degreewise decomposition $\ker L\oplus\operatorname{ran}L^*$ and using density of symmetric polynomials gives the full decomposition of $\operatorname{Sym}^3H^2$.

For nonzero primitive $U=\sum_{|\alpha|=m}U_\alpha z^\alpha$, let $P_U$ project onto $\overline{\operatorname{span}}\{(L^*)^jU:j\ge0\}$ and set
\[
 J_U(z)=\sum_{|\alpha|=m}\frac{\overline{U_\alpha}}{\alpha!}
 (\partial^\alpha\Psi)(z,z,z).
\]
Then
\begin{equation}\label{eq:primitive-trace}
 \|P_U\Psi\|^2=\frac{2m+2}{\pi\|U\|^2}
 \int_{\mathbb D}(1-|z|^2)^{2m+1}|J_U(z)|^2\,dA(z).
\end{equation}
With the inner product linear in its first argument, $J_U^{(j)}(0)=\langle\Psi,(L^*)^jU\rangle$. The orthogonal expansion on the left of \eqref{eq:primitive-trace} and the radial integral of the Taylor series on the right both give $\sum_{j\ge0}|J_U^{(j)}(0)|^2/(j!(2m+3)_j\|U\|^2)$.

Primitivity means simultaneous translation invariance. Centering $w_i=z_i-(z_1+z_2+z_3)/3$ gives $e_1(w)=0$, so the elementary symmetric polynomials $e_2(w),e_3(w)$ generate the symmetric primitives. In degrees $0,2,4$ these spaces are one-dimensional, with generators
\[
 U_0=1,\qquad U_2=\sum_i z_i^2-\sum_{i<j}z_i z_j,\qquad U_4=U_2^2,
 \qquad \|U_2\|^2=6,\quad \|U_4\|^2=54.
\]
Write $P_m=P_{U_m}$ for $m=0,2,4$. Substitution gives
\[
 J_{U_0}=g^3,\qquad J_{U_2}=3(g_0^2g_2-g_0g_1^2)=\frac34g^3S_f,
 \qquad J_{U_4}=3g_0^2g_4-12g_0g_1g_3+9g_0g_2^2.
\]
By \eqref{eq:primitive-trace}, the first two terms of \eqref{eq:three-diagonal-terms} sum to $\|P_0\Psi\|^2+\tfrac7{27}\|P_2\Psi\|^2$. Write the third as $Z^2$ with $Z\ge0$. The triangle inequality in \eqref{eq:four-transverse-jet} gives
\begin{equation}\label{eq:four-jet-control}
 \sqrt{\frac{99}{875}}\|P_4\Psi\|
 \leq Z+\sqrt{\frac{11}{189}}\|P_2\Psi\|.
\end{equation}
In \eqref{eq:four-jet-control}, $(C_7/C_{-1})54(33/1280)^2=99/875$. The other coefficient uses the Kraus--Nehari estimate
\[
 (1-|z|^2)^2 |S_f(z)|\leq6.
\]
For univalent $F(z)=z+c_2z^2+c_3z^3+\cdots$, the area theorem \cite{duren} for $1/F(1/z)$ gives $|S_F(0)|=6|c_3-c_2^2|\le6$. Precompose $f$ with a disk automorphism taking $0$ to $z$ and normalize by an affine map. The Schwarzian chain rule gives the stated bound at $z$. For the last term of \eqref{eq:four-transverse-jet} we use
\[
 (1-|z|^2)^9 |S_f|^4\le36(1-|z|^2)^5|S_f|^2,\qquad
 (C_7/C_{-1})10\cdot36(11/2048)^2(16/9)=11/189.
\]
This proves \eqref{eq:four-jet-control}. Cauchy--Schwarz gives
\[
 Z^2+\frac4{81}\|P_2\Psi\|^2\ \geq
 \frac{(4/81)(99/875)}{4/81+11/189}\|P_4\Psi\|^2
 =\frac{396}{7625}\|P_4\Psi\|^2\geq\frac7{135}\|P_4\Psi\|^2.
\]
Substituting in \eqref{eq:three-diagonal-terms} gives
\begin{equation}\label{eq:weights-024}
 \frac{D(E)}{D(\mathbb D)}\geq
 \|P_0\Psi\|^2+\frac{17}{81}\|P_2\Psi\|^2+\frac7{135}\|P_4\Psi\|^2.
\end{equation}

Let $A_{12}$ project in the first two variables onto the closed span of $(1-z_1\bar a)^{-1}(1-z_2\bar a)^{-1}$, $a\in\mathbb D$, acting identically on the third factor.
Define $A_{23},A_{31}$ cyclically and $A=(A_{12}+A_{23}+A_{31})/3$ on the symmetric space. For diagonal restriction $Rh(z)=h(z,z)$, $A_{12}=(R^*R)\otimes I$ \cite[Lemma 18 and its proof]{bbhop}. Restricting the two-variable Hardy kernel to the diagonal gives $(1-z\bar a)^{-2}$, the reproducing kernel for the squared Bergman norm $\|h\|^2=\pi^{-1}\int_{\mathbb D}|h|^2\,dA$. Hence
\begin{equation}\label{eq:area-pair-projection}
 \langle A\Psi,\Psi\rangle=\langle A_{12}\Psi,\Psi\rangle
 =\frac1\pi\int_{\mathbb D}|g|^4\,dA=b.
\end{equation}
In pair degree $j$, the range is spanned by $q_j=\sum_{k=0}^j z_1^kz_2^{j-k}$. Writing $L_{12}$ for the first two summands of $L$, we have $L_{12}q_j=(j+1)q_{j-1}$ and $L_{12}^*q_j=(j+1)q_{j+1}$, with $q_{-1}=0$. The span of the $q_j$ is invariant under both pair operators, as is its orthogonal complement by adjointness. Hence $[A_{12},L]=[A_{12},L^*]=0$ on polynomials, and likewise for the cyclic pairs.

On degree-$m$ symmetric primitives $A$ has rank at most one, with possible nonzero eigenvalue
\begin{equation}\label{eq:pair-recoupling}
 r_m=\frac13\left(1+\frac{2(-1)^m}{m+1}\right).
\end{equation}
On all degree-$m$ primitives, $\operatorname{ran} A_{12}=\operatorname{span}\{V_{12}\}$ for
\[
 V_{12}=\int_0^1(tz_1+(1-t)z_2-z_3)^m\,dt.
\]
Indeed, in each pair degree the coefficients in $\operatorname{ran} A_{12}$ are equal, so $z_1=z_2$ determines the polynomial. Translation invariance and homogeneity force its restriction to be a multiple of $(z_1-z_3)^m$. Expanding $V_{12}$ gives equal coefficients in each pair degree and $V_{12}(z_1,z_1,z_3)=(z_1-z_3)^m$. Define $V_{23},V_{31}$ cyclically. Since $A_{12}$ preserves the coefficient of $z_3^m$,
\[
 A_{12}V_{23}=A_{12}V_{31}=\frac{(-1)^m}{m+1}V_{12}.
\]
For symmetrization $S$, $A=SA_{12}$ on symmetric vectors and $SV_{12}=(V_{12}+V_{23}+V_{31})/3$. Since $A_{12}$ projects onto the line through $V_{12}$ on primitives, its compression has possible nonzero eigenvalue $\|SV_{12}\|^2/\|V_{12}\|^2$. The preceding pair identities give \eqref{eq:pair-recoupling}. Commutation with $L^*$ extends each primitive eigenvalue bound to the subspace it generates. In particular,
\[
 r_0=1,\qquad r_2=\frac59,\qquad r_4=\frac7{15},\qquad
 r_m\leq\frac37\quad(m\ge3,\ m\ne4).
\]
Thus on $\operatorname{Sym}^3H^2$,
\[
 P_0+\frac{17}{81}P_2+\frac7{135}P_4\ \geq\ \frac{16}{9} A-\frac79 I.
\]
Indeed, the left coefficients equal $(16r_m-7)/9$ for $m=0,2,4$, and $16A-7I\le0$ on all other primitive subspaces. Testing on $\Psi$ and using \eqref{eq:weights-024} and \eqref{eq:area-pair-projection} gives \eqref{eq:conformal-unscaled}, proving Proposition~\ref{prop:conformal}.

\subsection{Overlap area and chord moments}\label{sec:chords}
We call a bounded domain with $C^1$ boundary regular. Averaging the overlap with translates gives a lower bound for $D(E)$.

\begin{lemma}\label{cov}
Let $E$ have finite perimeter and area $0<V<\infty$. Then $P(E)D(E)\ge\pi^2V^2/2$. If $E$ is a bounded connected regular domain, then
\begin{equation}\label{covo}
 \frac{P(E)D(E)}{V^2}\ge \frac{\pi^2}{2}+1-\frac{\pi^3 V}{3P(E)^2}.
\end{equation}
In the notation of \eqref{scaled},
\begin{equation}\label{AB}
 q\ge\frac{A}{p}-\frac{B}{p^3},\qquad
 A=\frac3{16}\left(1+\frac{\pi^2}{2}\right),\qquad B=\frac{\pi^2}{64}.
\end{equation}
\end{lemma}
\begin{proof}
Write $P=P(E)$ and $g(r)=\langle|E\cap(E+ru)|\rangle_u$, where $\langle\cdot\rangle_u$ denotes the mean on the unit circle. One-dimensional variation along lines parallel to $u$ gives
\[
 |E\mathbin\triangle(E+ru)|\le r\int_{\partial^*E}|u\cdot\nu_E|\dd\mathcal H^1.
\]
Averaging, with $\langle|u\cdot\nu_E|\rangle_u=2/\pi$ and $|E\mathbin\triangle(E+ru)|=2(V-|E\cap(E+ru)|)$, yields
\[
 g(r)\ge b(r):=(V-Pr/\pi)_+.
\]
Fubini's theorem in polar coordinates gives
\begin{equation}\label{moments}
 D(E)=\pi\int_0^\infty g(r)\dd r,\qquad
 V^2=2\pi\int_0^\infty r g(r)\dd r.
\end{equation}
The first identity and the lower bound on $g$ give $D(E)\ge\pi\int_0^\infty b(r)\dd r=\pi^2V^2/(2P)$.

For bounded connected regular $E$, each orthogonal projection $\operatorname{proj}_u E$ onto $\mathbb{R}u$ is an interval. Each nonempty perpendicular slice has at least two boundary points, so slicing gives $2|\operatorname{proj}_u E|\le P$, hence $2\diam E\le P$ by taking the supremum over $u$. Since $0\le b\le g$ and $g(r)=0$ for $r>\diam E$,
\[
 \frac{V^2}{2\pi}-\frac{\pi^2V^3}{6P^2}
 =\int_0^\infty r(g-b)\dd r
 \le \frac{P}{2}\left(\frac{D(E)}{\pi}-\frac{\pi V^2}{2P}\right).
\]
Rearranging gives \eqref{covo}, and dividing by $P(B[V])D(B[V])/V^2=16/3$ yields \eqref{AB}.
\end{proof}

For $B_R$, the squared chord length gives the energy in \eqref{f}, since
\[
 2D(B_R)=\int_0^\pi\int_{-R}^R4(R^2-s^2)\dd s\dd\theta=\frac{16\pi R^3}{3}.
\]

\begin{lemma}\label{chordmoment}
Let $E$ be a bounded connected regular domain. Set $W=P(\operatorname{conv}E)$, $d=\diam E$, and let $\ell(L)=|E\cap L|$ denote the total length of a line section. With $\dd L=\dd s\dd\theta$ the invariant measure on unoriented lines, we have
\begin{equation}\label{third}
 3V^2\le\int\ell(L)^3\dd L+\frac29 d^3(P(E)-W)
\end{equation}
and
\begin{equation}\label{diam}
 d\le\min\left\{\frac W2,\frac{W+\sqrt{W^2-4\pi V}}{\pi}\right\}.
\end{equation}
\end{lemma}
\begin{proof}
We parametrize each unoriented line $L$ by its angle $0\le\theta<\pi$ and signed offset $s$. Write $S=E\cap L$, $\ell=|S|$, and let $N$ count the component intervals of $S$. We integrate over $\ell>0$. By connectedness, $E$ and its convex hull have the same projections up to endpoints. Thus $\int 1\dd L=W$ by Cauchy's perimeter formula. Slicing, Fubini's theorem, and the change of variables below give
\[
 \int N\dd L=P(E),\qquad \int\ell\dd L=\pi V,\qquad
 \int\ell^2\dd L=2D(E).
\]
Writing $x_L(a)$ for the point at coordinate $a$ on $L$, the map $(L,a,b)\mapsto(x_L(a),x_L(b))$ has Jacobian $|a-b|$. Applying this change of variables to the constant integrand on $E\times E$ gives
\[
 V^2=\int\!\int_{S\times S}|a-b|\dd a\dd b\dd L.
\]
Closing all gaps gives an interval $I$ with $\int_{I\times I}|a-b|\dd a\dd b=\ell^3/3$. Restoring a gap of length $g$ increases the distance between points on opposite sides by $g$. If the two sides have lengths $\ell_-,\ell_+$, the increase in the integral is $2g\ell_-\ell_+\le 2[(g+\ell_-+\ell_+)/3]^3\le2d^3/27$. Summing over the $N-1$ gaps and integrating gives \eqref{third}.

The endpoints of a diameter divide the hull boundary into two arcs of length $\ge d$, so $2d\le W$. For the second bound in \eqref{diam}, write the support function as
\[
 h(\theta)=a_0+\sum_{n\ge1}(a_n\cos n\theta+b_n\sin n\theta).
\]
From $W=\int_0^{2\pi}h$ and $|\operatorname{conv}E|=\tfrac12\int_0^{2\pi}(h^2-h'^2)$, Parseval's identity gives
\[
 W^2-4\pi|\operatorname{conv}E|
 =2\pi^2\sum_{n\ge2}(n^2-1)(a_n^2+b_n^2).
\]
The support-function identities follow by outer normal parametrization for smooth strictly convex bodies, and extend to arbitrary convex bodies by approximation. Since $d=\max_\theta(h(\theta)+h(\theta+\pi))$, Cauchy--Schwarz on the even modes and $\sum_{j\ge1}(4j^2-1)^{-1}=1/2$ give
\[
 \pi d-W\le\sqrt{W^2-4\pi|\operatorname{conv}E|}\le\sqrt{W^2-4\pi V}.
\]
Together with $2d\le W$, this proves \eqref{diam}.
\end{proof}

\begin{lemma}\label{lemma:endpoint-large}
Every bounded connected regular planar domain with $p\ge1063/1000$ satisfies
\[
 p+\sqrt2\,q>1+\sqrt2.
\]
\end{lemma}
\begin{proof}
Normalize $|E|=\pi$ by dilation and write $W=2\pi u$, $1\le u\le p$. For $d_0\ge\diam E$, Lemma~\ref{chordmoment} gives
\[
 3\pi^2\le\int\ell^3\dd L+\frac29d_0^3(P(E)-W),\qquad
 \left(\int 1\dd L,\int\ell\dd L,\int\ell^2\dd L\right)=(W,\pi^2,2D(E)),
\]
over $\ell>0$. Integrating $(d_0-\ell)(\ell-z)^2\ge0$ for $z\ge0$ gives
\begin{equation}\label{optimized-chord}
 (d_0+2z)\,2D(E)\ge
 3\pi^2+(2d_0z+z^2)\pi^2-d_0z^2 W
 -\frac29d_0^3\big(P(E)-W\big).
\end{equation}

Take
\[
 c=1.414214>\sqrt2,\qquad k_0=9.86960<\pi^2<9.86961=k_1,
 \qquad \eta=\frac9{10},\qquad r=\frac43.
\]
Since $q\le1$, it suffices to prove $p+cq-1-c>0$. For $p\ge r$, \eqref{AB} gives
\[
 p^3(p+cq-1-c)\ge
 p^4-(1+c)p^3+\frac{3c}{16}(1+k_0/2)p^2-\frac{ck_0}{64},
\]
since the coefficient of $\pi^2$ is $c(6p^2-1)/64>0$. In powers of $x=p-r\ge0$, the quartic has coefficients $a_0>0.017$, $a_1>0.802$, $a_2>2.583$, $a_3>2.919$, $a_4=1$, so it is positive.

For $1063/1000\le p\le r$, substituting $d_0=2\pi gu$ and $z=\eta\pi/(2u)$ in \eqref{optimized-chord} gives
\begin{align*}
 32u^3\left(gu+\frac{\eta}{2u}\right)(p+cq-1-c)
 &\ge J(u,p;g),\\
 J(u,p;g)
 &=32u^3\left(gu+\frac{\eta}{2u}\right)(p-1-c)\\
 &\quad+3cu^3\left(3+k_0g(2\eta-\eta^2)
       +\frac{k_0\eta^2}{4u^2}
       -\frac{32}{9}k_1g^3u^3(p-u)\right).
\end{align*}
By \eqref{diam}, we may take $g=1/2$ or
\[
 g=G(u):=\frac{100000}{314159}
   \left(1+\frac12\left(\frac{17}{50}
             +\frac{50}{17}(1-u^{-2})\right)\right).
\]
The latter follows from $\diam E/W\le(1+\sqrt{1-u^{-2}})/\pi$ and
$2\sqrt{1-u^{-2}}\le17/50+(50/17)(1-u^{-2})$.

Since $J$ is affine in $p$, it suffices to check $p\in\{p_{\min},p_{\max}\}$. The last column gives lower bounds for the Bernstein coefficients at these endpoints, respectively.
\[
\begin{array}{c|c|c|c|c}
 [a,b]&g&(p_{\min},p_{\max})&\text{degrees}
       &\text{coefficient lower bounds}\\ \hline
 {[1,1063/1000]}&G(u)&(1063/1000,r)&(7,7)&(0.007,4.616)\\
 {[1063/1000,28/25]}&G(u)&(u,r)&(5,7)&(0.007,3.237)\\
 {[28/25,r]}&1/2&(u,r)&(5,7)&(0.537,1.836)
\end{array}
\]
For each entry, set $u=a+(b-a)y$ and expand $J(u,p;g)=\sum_{j=0}^n A_j y^j$ with the indicated $p,g$. Its Bernstein coefficients are
\[
 \sum_{j=0}^{i}\frac{\binom ij}{\binom nj}A_j,\qquad 0\le i\le n.
\]
Equivalently, one can recover each polynomial by rational interpolation at $y=i/n$, $0\le i\le n$. The Bernstein basis functions $\binom ni y^i(1-y)^{n-i}$ are nonnegative and sum to one on $[0,1]$, so the positive coefficient bounds give $J>0$ throughout.
\end{proof}

\subsection{Uniqueness at the first transition}
\begin{proposition}\label{endpoint-unique}
At $V=V_*$ the disk is the unique minimizer up to translation.
\end{proposition}
\begin{proof}
Frank and Nam \cite[Theorem 1]{fn} give existence at $V_*$. By Kn\"upfer and Muratov \cite[Proposition 2.1]{km}, after rescaling their coefficient of $D$, each minimizer has a bounded connected open representative $E$ with $C^{2,\beta}$ boundary for some $\beta>0$ and finitely many holes. Disk comparison gives $p+\sqrt2 q\le1+\sqrt2$, hence $p<1063/1000$ by Lemma~\ref{lemma:endpoint-large}. Isoperimetric equality settles $p=1$.

Suppose $1<p<1063/1000$. With $\kappa>0$ on a disk boundary, the fixed-area first variation and dilation give
\[
 \kappa(x)+v(x)=\lambda,\qquad v(x)=\int_E\frac{\dd y}{|x-y|},
 \qquad 2V_*\lambda=P(E)+3D(E).
\]
For a hole with boundary $\Gamma$ of length $L$, the outer boundary encloses area at least $V_*$. The isoperimetric inequality thus gives $L\le P(E)-2\sqrt{\pi V_*}=2(p-1)\sqrt{\pi V_*}$. Since $\int_\Gamma\kappa\,\dd s=-2\pi$, integration on $\Gamma$, rearrangement about $x$, and the dilation identity give
\[
 \lambda+\frac{2\pi}{L}\le\sup_x v(x)\le2\sqrt{\pi V_*},
 \qquad \lambda\ge p\sqrt{\pi/V_*}.
\]
Hence $2V_*\ge p+(p-1)^{-1}>1000/63>2V_*$. Thus $E$ is simply connected with regular Jordan boundary.

Proposition~\ref{prop:conformal} yields
\[
 p+\sqrt2 q-1-\sqrt2
 \ge (p-1)\left[1+\frac{\sqrt2}{9}(9-7p-7p^2)\right]>0.
\]
The bracket decreases with $p$. At $p=1063/1000$ it is positive since $2(7p+7p^2-9)^2<81$. The strict inequality contradicts disk comparison.
\end{proof}

\section{Classification at every area}\label{sec:global}
To determine $e(V)$ from Proposition~\ref{endpoint-unique}, we prove nonattainment for $V\ge5\pi/4$ and use a generalized minimizer at $V=5\pi/4$ to cover $V_*<V<5\pi/4$.

\subsection{Nonattainment at large areas}

\begin{lemma}\label{lem:large}
The infimum is not attained for $t\ge 5/3$, equivalently for
$V\ge 5\pi/4$. Every bounded connected regular domain satisfies
\begin{equation}\label{eq:largeinterval}
 p+tq>\sqrt2+\frac{t}{\sqrt2}
 \qquad (5/3\le t\le 8/3).
\end{equation}
\end{lemma}

\begin{proof}
By \eqref{AB} and linear interpolation in $t$, \eqref{eq:largeinterval} follows from
\[
 L_t(p):=p+t\left(\frac{A}{p}-\frac{B}{p^3}\right)
          -\sqrt2-\frac{t}{\sqrt2}>0
 \qquad (p\ge1,\ t\in\{5/3,8/3\}).
\]
At $t=8/3$,
\[
 L_{8/3}'(p)=\frac{(p^2-1/2)(p^2-\pi^2/4)}{p^4},
 \qquad
 \min_{p\ge1}L_{8/3}(p)=L_{8/3}(\pi/2)
 =\pi+\frac{2}{3\pi}-\frac{7\sqrt2}{3}>\frac1{20},
\]
using $3.14<\pi<22/7$ and $\sqrt2<99/70$.
At $t=5/3$, the bounds $\sqrt2<141422/100000$ and $\pi^2>9869/1000$ give
\begin{align*}
 p^3L_{5/3}(p)
 &=p^4-\frac{11\sqrt2}{6}p^3+\frac5{16}p^2
       +\frac{5\pi^2}{192}(6p^2-1)\\
 &>p^4-\frac{11}{6}\frac{141422}{100000}p^3+\frac5{16}p^2
       +\frac{5}{192}\frac{9869}{1000}(6p^2-1)=:Q(p).
\end{align*}
For $r=11/10$, direct substitution gives
\[
 Q''(1)>\frac3{20},\quad Q'''(p)>0\ (p\ge1),\quad
 Q(r)>\frac{14}{100000},\quad
 -\frac8{1000}<Q'(r)<0,\quad Q''(r)>1.
\]
Hence $\min_{[1,r]}Q=Q(r)$. For $p\ge r$, Taylor's formula gives
\[
 Q(p)\ge Q(r)+Q'(r)(p-r)+\tfrac12(p-r)^2
       \ge Q(r)-\tfrac12Q'(r)^2>\frac1{10000}.
\]
This proves \eqref{eq:largeinterval}. By Kn\"upfer and Muratov
\cite[Proposition~2.1]{km}, every minimizer has a bounded connected regular representative.
Comparison with two equal disks whose separation tends to infinity then contradicts \eqref{eq:largeinterval}.

For $t>8/3$ we follow Frank, Killip and Nam \cite{fkn}. Suppose $E$ minimizes at area $V$.
For $(u,h)\in\mathbb S^1\times\mathbb R$, set
\[
 E_{u,h}^{\pm}=E\cap\{x:\ \pm(x\cdot u-h)>0\},\qquad
 \ell_u(h)=\mathcal H^1(E\cap\{x:\ x\cdot u=h\}).
\]
Separating $E_{u,h}^-$ and $E_{u,h}^+$ gives, for almost every $h$,
\[
 \int_{E_{u,h}^{-}}\int_{E_{u,h}^{+}}
       \frac{\dd y\dd x}{|x-y|}\le 2\ell_u(h).
\]
Integration in $h$ and averaging over $u$ give
\[
 \frac{V^2}{\pi}
 =\int_E\int_E\frac{1}{|x-y|}
        \int_{\mathbb S^1}((y-x)\cdot u)_+\frac{\dd u}{2\pi}
          \dd y\dd x
 \le 2V .
\]
Thus $V\le2\pi$, or $t\le8/3$, a contradiction.
\end{proof}

\subsection{Optimal partitions and generalized minimizers}

For $t=V/V_c$, write
\[
 I(t)=\frac{e(V_ct)}{2\sqrt{\pi V_c}},\qquad
 F(t)=\sqrt t(1+t).
\]
The normalized energy is $\sqrt t(p+tq)$ for a shape with parameters $p,q$ and $F(t)$ for a disk.

\begin{lemma}\label{partition}
Among finite or countable partitions of $t$ into positive disk areas,
the least sum of disk energies is
\begin{equation}\label{envel}
 G(t)=\min_{n\ge1}\sqrt t\,(\sqrt n+t/\sqrt n).
\end{equation}
Every optimal partition has equal parts. The count $n$ is optimal
precisely when $\sqrt{(n-1)n}\le t\le\sqrt{n(n+1)}$.
At each positive endpoint both adjacent counts are optimal.
\end{lemma}

\begin{proof}
Set $s=x+y$ and $u=\sqrt x+\sqrt y$. Then
\[
 F(x)+F(y)=(1+3s/2)u-u^3/2,\qquad
              \sqrt s\le u\le\sqrt{2s}.
\]
Strict concavity in $u$ gives
\[
 F(x)+F(y)>\min\{F(s),2F(s/2)\}\qquad (x,y>0,\ x\ne y).
\]
Thus on the compact simplex $\sum_{i=1}^N x_i=t$, $x_i\ge0$, every minimizer has equal positive parts.
Letting $N\to\infty$ gives \eqref{envel}, since $nF(t/n)\to\infty$.
For a countable partition of finite cost, we merge the tail into one part. The resulting finite partitions satisfy
$\sum_{i\le N}F(x_i)+F(\sum_{i>N}x_i)\to\sum_iF(x_i)$.
An infinite partition contains unequal positive parts and cannot minimize. Finally,
\[
 (n+1)F\left(\frac{t}{n+1}\right)-nF\left(\frac tn\right)
 =\sqrt t\,(\sqrt{n+1}-\sqrt n)
       \left(1-\frac t{\sqrt{n(n+1)}}\right),
\]
which gives the optimal counts.
\end{proof}

Novaga and Pratelli \cite[Proposition~1.2]{np} give a finite generalized minimizer at each area for the radial, decreasing, locally integrable kernel $g(x)=1/(2|x|)$.
Single-component families give the upper bound $e(V)$ for the generalized infimum. Conversely, let $E_1,\ldots,E_N$ be bounded with $\sum_i|E_i|=V$. For $e_1=(1,0)$,
\[
 e(V)\le\lim_{R\to\infty}\EE\!\left(\bigcup_{i=1}^N(E_i+iR e_1)\right)
 =\sum_i\EE(E_i),
\]
since the mutual interactions vanish in the limit. For unbounded competitors, coarea gives common radii $R_j\uparrow\infty$ with $\mathcal H^1(E_i\cap\partial B_{R_j})\to0$. Truncation at these radii preserves the perimeters in the limit, and the Coulomb energies converge by monotone convergence. Dilations tending to the identity restore the prescribed areas. Thus the infima agree, and every family realizing $e(V)$ in the sense of Section~\ref{sec:intro} satisfies $\EE(E_i)=e(|E_i|)$, since replacing a nonoptimal component lowers the sum.

\begin{proof}[Proof of Theorem~\ref{main}]
By isoperimetry, $p\ge1$ with equality only for a disk up to translation and null sets.
Proposition~\ref{endpoint-unique} gives $p-1+\sqrt2(q-1)\ge0$. Hence
\[
 p+tq-(1+t)\ge(1-t/\sqrt2)(p-1)\qquad (0<t<\sqrt2),
\]
which proves uniqueness of the disk.

Let $T=5/3$. Two equal disks at increasing separation give $I(T)\le G(T)=\sqrt{2T}(1+T/2)$.
For a generalized minimizer at $T$, write $s_i=|E_i|/V_c$.
If $\max_i s_i\le\sqrt2$, all components are disks and Lemma~\ref{partition} gives $I(T)=\sum_i F(s_i)\ge G(T)$.

Suppose $s=\max_i s_i>\sqrt2$. Lemma~\ref{lem:large} excludes $s=T$, so
\[
 0<\delta=T-s<T-\sqrt2<\frac4{15}.
\]
The remaining components have total energy at least $I(\delta)=F(\delta)$ by separation.
Let $J(v)=\sqrt v(p+vq)$ be the normalized energy of the large component dilated to area $vV_c$.
The component is connected and regular, so \eqref{eq:largeinterval} gives $J(T)>G(T)$. Scaling back to $s$ and using $p\ge1$, we obtain
\[
 J(s)=\left(\frac{s}{T}\right)^{3/2}J(T)+\frac{\delta}{T}p\sqrt s
      >\left(\frac{s}{T}\right)^{3/2}G(T)+\frac{\delta}{T}\sqrt s .
\]
Since $\delta^{-1/2}+\delta^{1/2}$ decreases on $(0,1)$,
\[
 \frac{F(\delta)}{\delta}>
 \frac{19}{2\sqrt{15}}>
 \frac{33}{2\sqrt{30}}-\frac35>
 \frac{3G(T)}{2T}-\frac{\sqrt s}{T}.
\]
Using $1-(s/T)^{3/2}\le 3\delta/(2T)$, we obtain $I(T)\ge J(s)+F(\delta)>G(T)$, a contradiction. Hence $I(T)=G(T)$.

At $t=\sqrt2$, Proposition~\ref{endpoint-unique} gives $p+tq\ge\sqrt2+t/\sqrt2$.
At $t=T$ this inequality is strict for every shape by $I(T)=G(T)$ and Lemma~\ref{lem:large}.
Affine interpolation and comparison with two equal disks at increasing separation give
\[
 p+tq>\sqrt2+\frac{t}{\sqrt2}
       =\frac{I(t)}{\sqrt t}\qquad (\sqrt2<t<T).
\]
Together with Lemma~\ref{lem:large}, this excludes minimizers for $t>\sqrt2$.
Thus each component minimizes at some $s_i\le\sqrt2$ and is a disk. By Lemma~\ref{partition},
$I(t)=\sum_iF(s_i)\ge G(t)$, while separating the optimal disks gives $I(t)\le G(t)$.
Substituting $t=4V/(3\pi)$ in \eqref{envel} gives \eqref{optimal-energy}.
The equality cases, including both configurations at each $V_n$, follow from Lemma~\ref{partition}.
\end{proof}

\subsection{Heinrich's chord-power conjecture}

\begin{corollary}\label{chord}
Let $E$ have finite perimeter and positive finite area in the plane.
For every $n\ge1$ such that $\sqrt n\le p\le\sqrt{n+1}$,
\begin{equation}\label{polygon}
 q\ge\frac{\sqrt n+\sqrt{n+1}-p}{\sqrt{n(n+1)}}.
\end{equation}
In particular,
\begin{equation}\label{heinrich}
 P(E)D(E)\ge\frac{16}{3}|E|^2,
\end{equation}
with equality precisely for disks up to null sets.
\end{corollary}
Heinrich \cite{heinrich} conjectured in 2009 that every planar convex body $K$ of positive area satisfies
\[
 P(K)I_2(K)\ge\frac{32}{3}|K|^2,
\]
with equality precisely for disks. He proved this for triangles, rectangles, regular polygons and ellipses \cite{heinrich}, and later obtained bounds for convex quadrangles \cite{heinrich12}. For convex $K$, the conjecture follows from Corollary~\ref{chord}. The change of variables in the proof of Lemma~\ref{chordmoment}, applied to $K\times K$, gives
\[
 I_2(K)=\int_0^\pi\int_{\mathbb R}\ell_K(\theta,s)^2\dd s\dd\theta=2D(K).
\]
Here $\dd\theta$ is Heinrich's angular measure on $[0,\pi)$. With $\dd\theta/\pi$ the integral is $I_2(K)/\pi$, as in Lutwak, Xi, Yang and Zhang \cite[(1.15)]{lxyz}.

\begin{proof}[Proof of Corollary~\ref{chord}]
We dilate $E$ to area $V_n$. At $t_n=\sqrt{n(n+1)}$, Theorem~\ref{main} gives $p+t_nq\ge\sqrt n+\sqrt{n+1}$, equivalently \eqref{polygon}. Since
\[
 \frac{\sqrt n+\sqrt{n+1}-p}{\sqrt{n(n+1)}}-\frac1p
 =\frac{(p-\sqrt n)(\sqrt{n+1}-p)}{p\sqrt{n(n+1)}}\ge0,
\]
we obtain $pq\ge1$. Now $P(B[V])D(B[V])=16V^2/3$ gives \eqref{heinrich}. If $pq=1$, equality in \eqref{polygon} forces the dilated set to attain $e(V_n)$. Theorem~\ref{main} then gives $n=1$ and $E=B[V]$ up to translation and null sets. Every disk attains equality.
\end{proof}

\section*{Acknowledgement}
We used AI assistance in developing and checking some of the mathematical arguments.

\end{document}